\documentclass{amsart}
\usepackage{amsmath,amssymb,mathtools}
\usepackage[utf8]{inputenc}
\usepackage{graphicx}
\usepackage{mathrsfs}

\usepackage{enumerate}
\newtheorem{theorem}{Theorem}[section]
\newtheorem{corollary}[theorem]{Corollary}
\newtheorem{lemma}[theorem]{Lemma}
\newtheorem{proposition}[theorem]{Proposition}

\newtheorem{definition}[theorem]{Definition}
\theoremstyle{remark}
\newtheorem{remark}[theorem]{Remark}
\newcommand{\R}{\mathbb R}
\newcommand{\Ran}{\mathbb R_{\mathrm{an}}}
\newcommand{\length}{\operatorname{lg}}
\newcommand{\epi}{\operatorname{epi}}
\newcommand{\hyp}{\operatorname{hyp}}
\newcommand{\cl}{\operatorname{cl}}

\title[The Hardt conjecture  \dots]{The Hardt Conjecture in the plane and the general case of dimension one with a two-dimensional counterexample in higher dimensions}
\author{Maciej Denkowski}
\author{Michał Kosiba}
\address{Jagiellonian University, Faculty of Mathematics and Computer Science, Łojasiewicza 6, 30-348 Kraków, Poland}
\email{maciej.denkowski@uj.edu.pl}
\email{michal.kosiba@doctoral.uj.edu.pl}

\begin{document}

\begin{abstract}
This paper is devoted to proving the Hardt conjecture in the plane. The method used applies directly to the general case of one-dimensional sets. We also construct
a compact, Lipschitz normally embedded $\mathscr{C}^{1,1/2}$ semialgebraic surface in \(\mathbb{R}^3\) for which the inner
distance is not subanalytic. The obstruction is a logarithmic term in the distance
asymptotics.
\end{abstract}



\maketitle

\section{Introduction}

For $X\subset\R^n$ and $p,q\in X$, we define the \emph{inner distance} as
\[
 d_X(p,q)=\inf\{\length(\gamma)\mid \gamma\colon [0,1]\to X
 \text{ rectifiable},\ \gamma(0)=p,\ \gamma(1)=q\},
\]
where we have the length
\[
\operatorname{lg}(\gamma)
=\sup\left\{
\sum_{i=1}^{n}\|\gamma(t_i)-\gamma(t_{i-1})\|
\;\middle|\;
0=t_0<\dots<t_n=1,\quad n\in\mathbb{N}
\right\}
\]
with the Euclidean norm $||\cdot||$. 
We put $d_X(p,q)=+\infty$ when no such curve exists. If $X$ is nonempty and closed, and assuming this distance is well-defined (i.e. finite), this is not only a metric on $X$ but also the greatest lower bound is attained on a Lipschitz arc (see \cite{KurdykaOrro1997}). In particular, this is the case when $X$ is assumed to be subanalytic (every connected subanalytic set is rectifiably connected). For subanalytic geometry we refer the reader to \cite{DS} and \cite{Valette2025}, for definable sets to \cite{vanDenDries1998}, and to \cite{DD} for a survey.

Subanalyticity of $d_X$ means subanalyticity of its finite-valued graph in $\R^n\times\R^n\times\R$ meaning we do not have merely to check it at the points of the graph, but at all points of the ambient space. 

Robert Hardt in \cite{Hardt1983} (as reported by Bernig and Lytchak \cite{BernigLytchak2007}) asked whether the inner metric of a closed connected subanalytic subset of Euclidean space is subanalytic. For quite a long time the only advance in the problem was the one made by Kurdyka and Orro in \cite{KurdykaOrro1997} who proved that this inner metric admits subanalytic approximations with arbitrarily small multiplicative distortion:

\begin{theorem}[See \cite{KurdykaOrro1997}]\label{KO}
    Let $X\subset\mathbb{R}^n$ be nonempty, closed, connected and subanalytic. Then for any $\varepsilon>0$, there exists a subanalytic metric $d_{X,\varepsilon}\colon X\times X\to [0,+\infty)$ such that $d_X(x,y)\leq d_{X,\varepsilon}(x,y)\leq (1+\varepsilon) d_X(x,y)$, for some $C>0$ and any $x,y\in X$.
\end{theorem}

The approximative subanalytic metric is called {\it the pancake metric}. Related finite-chain constructions, notably the {\it pancake decomposition} as it is called nowadays (see also \cite{DD}), introduced therein and studied further by  Birbrair and Mostowski in \cite{BirbrairMostowski2000}, provide thus metrics comparable to the inner distance. Our concern here is the exact distance. We obtain  the following result summarizing Theorems \ref{Plane bdd}, 

\begin{theorem}\label{thm:positive}
Let $X\subset\R^n$ be subanalytic.
If either $n\leq2$ or $\dim X\leq1$, the finite-valued graph of $d_X$ is subanalytic. If $X$ is bounded, this graph is globally subanalytic.
\end{theorem}

The restriction on ambient dimension in this assertion cannot be omitted: in Section~\ref{subsec:hardt-counterexample} we construct a compact two-dimensional semialgebraic subset of $\R^3$ for which the conclusion fails, including at the diagonal. Thus, for closed,  connected subanalytic sets, the positive results of Theorem~\ref{thm:positive} and the example yield a sharp distinction between ambient dimensions two and three or more. Of course, the case $n=1$ being trivial, we will give a proof only for $n=2$ (Theorems \ref{Plane bdd} and \ref{Plane gen}).

When looking locally, we use the standard description of globally subanalytic sets as the sets definable in $\Ran$, the real field expanded by restricted analytic functions. All definability below, unless otherwise stated, is in $\Ran$ with real parameters. To put it simply, a bounded subanalytic set is globally subanalytic. 
We can then use cylindrical cell decomposition, monotonicity (including its uniform version for families), definable triangulation and the one-variable Puiseux parametrization theorem; see \cite{vanDenDries1998,Valette2025} or \cite{DS}. Definable infima of nonempty sets bounded below are definable, by their first-order characterization. Note that we do not need the length of an arbitrary definable family of curves to be itself definable.

\textbf{Disclaimer:} The precise calculations for the example we give in Section 7 were checked  using ChatGPT.

\section{Basic notions and definitions}

Again we refer the reader to \cite{DS, Valette2025, DD}. Let us just recall that a subanalytic set is one that is locally in the ambient space the projection of a bounded semi-analytic set from some higher-dimensional space, while a semi-analytic set is one that is described locally in the ambient space by finitely many real analytic equations and inequalities. 

\begin{definition}
A map $f\colon E \rightarrow \mathbb{R}^{m}$, where $E \subset \mathbb{R}^{n}$ is a nonemepty subanalytic set, is subanalytic iff its graph $\Gamma_{f}$ is subanalytic in $\mathbb{R}^{n} \times \mathbb{R}^{m}$.
\end{definition}
The following useful definition is due to \L ojasiewicz.
\begin{definition}
A map $f \subset \mathbb{R}^{n} \times \mathbb{R}^{m}$ is said to be \textit{h-relatively compact} if the pre-image of any relatively compact subset of $\mathbb{R}^{m}$ is relatively compact. The map $f$ is called  \textit{v-relatively compact} if the image of any relatively compact subset of $\mathbb{R}^{n}$ is relatively compact.
\end{definition}

\begin{remark}
The composition $g \circ f$ of subanalytic functions is subanalytic provided that either $f$ is $v-relatively$ compact or $g$ is $h-relatively$ compact, see \cite{DS}. 
\end{remark}

Let us start by recalling a simple subanalicity criterion for functions (unless we are mistaken, this can be traced back to J.-B. Poly). 
\begin{lemma}
\label{poly}
Let $M,N,T$ be $\mathbb{R}$-analytic manifolds, and $A \subset M$ a subanalytic set. Assume that $g\colon T \rightarrow M$ is a proper subanalytic surjection and $f\colon A \rightarrow N$ a function such that $f \circ g$ is subanalytic. 
Then $f$ is subanalytic. It is also continuous if $f \circ g$ is continuous.
\begin{proof}
Since $g$ is proper, it is continuous and a closed mapping. As $g$ is surjective, we get $f^{-1}(F)=g((f \circ g)^{-1}(F))$ and thus $f$ is continuous if $f \circ g$ is continuous. 

Clearly, the domain $dom \ f \circ g=g^{-1}(A)$ is subanalytic because $g$ is continuous. The function $h:=g \times id_{N}$ is proper and $\Gamma_{f}=h(\Gamma_{f \circ g})$ which gives the subanalyticity as $h$ is 
    horizontally relatively compact.
\end{proof}
\end{lemma}
We shall denote by $\epi f:=\{(x,y)\in\R^2\mid x\in E, y\geq f(x)\}$ the epigraph of $f\colon E\to\mathbb{R}$ and by $\hyp  f:=\{(x,y)\in\R^2\mid x\in E, y\leq f(x)\}$ its hypograph. 

\section{Subsets of the plane}

We will be dealing with subanalytic subsets of the plane. Let us recall, that they are automatically semi-analytic (cf. \cite{DS}) which, in some sense, is responsible for the the Hardt Conjecture holding true. 

The first result concerns the case of a graph.
\begin{lemma}[Graph]
\label{wykres}
Let $f\colon [0,1) \rightarrow \mathbb{R}$ be a continuous, subanalytic function, analytic in $(0,1)$. 
Then the inner distance $d := d_{\Gamma_{f}}$ is subanalytic.
\begin{proof}
From the analytic Curve Selection Lemma we have the Puiseux expansion of $f$ --- for some $k \in \mathbb{N}_{*}$ the function $g(t):=f(t^{k})$ has an analytic extension through 0. Since $t \rightarrow t^{k}$ is injective for $t \geq 0$, we get a parametrization of the graph, $\gamma\colon [0,1) \rightarrow (t^{k}, g(t)) \in \Gamma_{f}$. Obviously, $\gamma$ is analytic (i.e. extends analytically through the origin). For $x_{i} = \gamma(t_{i})$, $i=1,2$, and $$d(x_{1},x_{2}) = \int_{t_{1}}^{t_{2}} \sqrt{k^{2}t^{2k-2}+g'(t)^{2}} \ dt.$$
The square root looses analycity at zero. The expression inside the square root vanishes only at $t=$. However, 
$g'$ is analytic so that we can write $g'(t)=t^{p}h(t)$ with $h(0) \neq 0, \ p \geq 0 $ and $h$ analytic. Now we have 
\[k^{2}t^{2k-2} + t^{2p}h(t)^{2}=t^{2q}l(t) \; \text{where} \; q \geq 0 \; \text{and} \; l \;\text{is analytic and positive in}  \;  [0,1) \]
This implies $ \tilde{l}(t) = \sqrt{l(t)}$ is analytic and thus putting $$L(t):=\int_{o}^{t} \tau^{q}\tilde{l}(\tau)d\tau$$ we get an analytic function. Therefore, $d(\gamma(t_{1}),\gamma(t_{2}))=|L(t_{2})-L(t_{1})|$ is subanalytic.\\
We obtained  that $d \circ (\gamma \times \gamma)$ is subanalytic which implies that $d$ is subanalytic as well, because $\gamma \times \gamma\colon [0,1)^{2} \rightarrow \Gamma_{f}^{2}$ is analytic, subanalytic and a proper surjection. Lemma \ref{poly} ends the proof.
\end{proof}
\end{lemma}

It is easy to obtain a slight, local generalisation already at this stage.

\begin{lemma}
Let $A \subset \mathbb{R}^{2}$ be a closed, subanalytic and connected set. Fix $a\in A$ such that $dim_{a}A=1$.\\
Then there is a neighbourhood $ U \ni a$ such that  $d_{A \cap U}$ is subanalytic. 
\begin{proof}
Without loss of generality $a=0$ and up to a linear change of coordinates, we may assume (e.g. by \L ojasiewicz's normal partitions) that in the rectangle neighborhood $P$ (we may even ask it to be the unit square centred at the origin) the set $A'=A \cap P$ should have the form $A'=\bigcup_{i=1}^{p+q} \Gamma_{f_{i}}$ with
\begin{itemize}
    \item $f_{i}:[0,1), 0 \rightarrow \mathbb{R},0 $ as in Lemma \ref{wykres}, $i=1,...,p$ and $f_{1}<...<f_{p}$ on (0,1)
    \item $f_{p+j}:(-1,0],0 \rightarrow \mathbb{R},0$ $f_{p+j}(-t)$ as in Lemma \ref{wykres}, $j=1,...,q$ and $f_{p+1},...,f_{p+q}$ on $(-1,0)$.
\end{itemize}
Denote $A_{i}:=\Gamma_{f_{i}}$, $i=1,...,p+q$. Then
 \[
d_{A'}(x,x') = 
\begin{cases} 
 d_{A_{i}}(x,x') & \text{if } \exists i:\; x,x' \in A_{i}\\
 d_{A_{i}}(x,0)+d_{A_{j}}(0,x'),       & \text{if } \exists i \neq j: x \in A_{i}, x' \in A_{j}.\end{cases}
\]
Let $\Gamma:=\Gamma_{d_{A'}}$, $\Gamma_{i}:=\Gamma_{d_{A_{i}}}$, the latter are subanalytic by first Lemma \ref{wykres}.\\
Let $\Gamma_{i,j}:=\{(x,x',t)\; | \; x \in A_{i}, x' \in A_{j}, t =d_{A_{i}}(x,0)+d_{A_{i}}(0,x') \}$ then $\Gamma = \bigcup_{i=1}^{p+q} \Gamma_{i} \cup \bigcup_{1 \leq i \leq j \leq p+q} \Gamma_{i,j}$. Then $T_{i}:=\{(x,d_{A_{i}}(x,0)) | x \in A_{i}\}=\pi(\Gamma_{i} \cap (A_{i} \times \{0\}\times \mathbb{R}))$ for $\pi(x,x',t)=(x,t)$. Since $\pi$ is analytic, proper on the closure so $T_{i}'s$ are subanalytic. \\
Next, $\Gamma_{i,j}=p(T_{i}\times T_{j})$ for $p(x,t,x',t')=(x,x',t+t')$ is analytic proper on $\overline{T_{i} \times T_{j}}$ because if $||(x,t,x',t')||\leq R$, then the inverse image on $\overline{T_{i}\times T_{j}}$ is bounded thanks to the fact that $t,t' \geq 0$.
Then $\Gamma_{i,j}$ are subanalytic so also $\Gamma$.
\end{proof}
\end{lemma}
Next we turn to epigraphs:
\begin{lemma}[Epigraph]\label{lem:epi}
Let $f$ be continuous and subanalytic on $[0,1]$ with constant convexity. Then $d_{\epi f}$ is globally subanalytic. A minimizing arc joining two points in $\epi f$ can be chosen to be a straight segment or the concatenation of two straight segments with a subarc of $\Gamma_f$ between them. 
\end{lemma}
\begin{proof} By the assumptions, $f$ is in fact globally subanalytic. 
If $f$ is convex, the epigraph is convex and the assertion is immediate. Suppose $f$ is concave. 

As $\epi f$ is closed, a minimizing path exists by the Arzel\`a--Ascoli argument from \cite{KurdykaOrro1997}.
Take distinct $p,q\in \epi f$ and let $\gamma\colon[0,L]\to \epi f$ be a minimizer parametrized by arclength. Every subpath is minimizing; in particular $\gamma$ is injective. Put $T=\gamma^{-1}(\Gamma_f)$, a closed subset of $[0,L]$. At every point of $\epi f\setminus \Gamma_f$, the epigraph agrees locally with $[a,b]\times\R$, hence a minimizing curve is locally straight off $\Gamma_f$, including at its vertical side boundaries. On every connected component of $[0,L]\setminus T$ the path consequently lies on a single straight segment (with its limiting endpoints included).

If $T$ were not connected, there would be a component $(s,t)$ of $[0,L]\setminus T$ with $s,t\in T$. The corresponding path must be the segment joining $\gamma(s)$ and $\gamma(t)$. The latter are distinct points of $\Gamma_f$, hence have distinct first coordinates. Concavity of $f$ implies their chord lies entirely in $\hyp  f$. However, this chord also lies in $\epi f$, therefore, it must be contained in $\Gamma_f$, contradicting $(s,t)\cap T=\varnothing.$ It follows that $T$ is empty or a closed interval, possibly a singleton. In the first case $\gamma$ is a segment; in the second its initial and terminal portions are segments, and its intermediate portion traverses a subarc of $\Gamma_f$ without backtracking.

Consequently, 
\[ d_{\epi f}(p,q)=\begin{cases}
 ||p-q||,&\text{if }[p,q]\subset \epi f,\\
 ||p-\xi||+d_{\Gamma_f}(\xi,\eta)+||\eta-q||, &\textrm{if } [p,q]\cap \Gamma_f=\{\xi, \eta\}.
 \end{cases}
\]
This can be written as one formula:
\[ d_{\epi f}(p,q)=\inf\{||p-\xi||+d_{\Gamma_f}(\xi,\eta)+||\eta-q||\mid [p,\xi]\cup[\eta,q]\subset \epi f\} \]
with the convention $d_{\Gamma_f}(\xi,\eta)=0$ whenever $\xi,\eta\not\in\Gamma_f$. 
These are first-order definable, while $d_{\Gamma_f}$ is subanalytic by Lemma \ref{wykres}. 
Taking the infimum (in fact a minimum) therefore proves the claim. 
\end{proof}
We move on to the case of prisms.
\begin{lemma}[Prism]\label{lem:strip}
Let $f,g\colon [a,b]\to\R$, with $a<b$, be continuous subanalytic functions such that pointwise $f\leq g$. Suppose that both functions have constant convexity (each its own). Consider the compact prism
\[
 C=\{(x,y)\in\R^2\mid a\leq x\leq b,\ f(x)\leq y\leq g(x)\}.
\]
Then $d_C$ is globally subanalytic. Moreover, every pair of points admits a minimizing curve with a subanalytic continuous parametrization.
\end{lemma}
\begin{proof}
As in the previous Lemma, a minimizing curve then exists by compactness and the prism is globally subanalytic. We distinguish four cases.

If $f$ is convex and $g$ concave, $C$ is convex and we have nothing to prove. 

If both functions are concave, take a minimising arc in $\epi f$ of the form given by Lemma~\ref{lem:epi}. Its graph portion lies in $C$, and the two straight segments (or the direct segment) lie in the convex set $\hyp  g$, since their endpoints do. Hence the arc lies entirely in $C$ which implies $d_C=d_{\epi f}|_{C\times C}$. If both functions are convex, similarly we get $d_C=d_{\hyp  g}|_{C\times C}$. These minimizers have, of course, definable parametrizations by the graphs and the segments.

It remains to consider the case of a concave $f$ and a convex $g$. The open convex sets
\[
 \{(x,y)\mid a<x<b,\ y<f(x)\},\qquad
 \{(x,y)\mid a<x<b,\ y>g(x)\}
\]
are disjoint. A separating affine line $\ell$ cannot be vertical, since both sets project onto $(a,b)$. Both sets are unbounded in the vertical direction, which readily implies that $\ell$ has the form $y=h(x)$ with $h$ affine and $f\leq h\leq g$; the inequalities extend to the endpoints by continuity. 
Write
\[
\begin{aligned}
 C_-&=\{(x,y)\mid a\leq x\leq b,\ f(x)\leq y\leq h(x)\},\\
 C_+&=\{(x,y)\mid a\leq x\leq b,\ h(x)\leq y\leq g(x)\}.
\end{aligned}
\]
Their inner distances are definable by the preceding cases (an affine function is both convex and concave), even if one of the prism should degenerate to become a graph. Their common part $S=\Gamma_h$ is a closed straight segment.

If $a,b$ belong to the same set, say $a,b\in C_-$, then the shortest path $\gamma\colon [0,L]\to C$ has to stay inside $C_-$. Indeed, if $\gamma\cap S\neq\varnothing$, then $t_1:=\min\{t\in [0,L]\mid \gamma(t)\in S\}$, $t_2:=\max\{t\in [0,L]\mid \gamma(t)\in S\}$ are well-defined with $t_1\leq t_2$. Replacing the subarc $\gamma|_{[t_1,t_2]}$ by the segment $[\gamma(t_1),\gamma(t_2)]\subset S$ shortens the path, contradicting the choice of $\gamma$.

Therefore, $d_C$ resrticted to $C_\pm\times C_\pm$ is equal to $d_{C_\pm}$ (accordingly). For $p\in C_-$ and $q\in C_+$, every joining path meets $S$; applying the same replacement and splitting at a point of $S$ yields
\[
 d_C(p,q)=\inf_{z\in S}\bigl\{d_{C_-}(p,z)+d_{C_+}(z,q)\bigr\}.
\]
The splitting of a minimizing path shows that the infimum is attained. Using minimizing curves of the already treated types on either side then gives a definably i.e. subanalytically parametrized minimizer. The formula is subanalytic which proves the assertion.
\end{proof}

Once we are done with the typical cells we consider adapted cell decompositions. First, in the globally subanalytic case. Let us denote by $cc(X)$ the family of connected components of $X$. Let us agree that a subanalytic {\it open band (over $(a,b)$)} is a set of the form 
\[
 C=\{(x,y)\in\R^2\mid a<x< b,\ f(x)< y< g(x)\}
\]
with $f,g\colon (a,b)\to \R\cup\{-\infty,+\infty\}$ satisfying pointwise $f<g$, both functions taking values in $\R$ unless constant, both subanalytic and continuous. The relaxation of the defining inequalities (one of them or both) leads to the general notion of {\it band} over an open interval \( (a, b)\) used in the next result.

\begin{proposition}\label{prop:decomposition}
Let $X\subset\R^2$ be bounded and subanalytic. Then there exist finitely many vertical lines $x=a_0,\ldots,x=a_N$ such that for every $S\in cc(X)$, each its nonempty trace $S\cap (a_i,a_{i+1})\times\R$on a strip, is either a graph or a band over \((a_i, a_{i+1})\). The graph functions extend continuously to $[a_i,a_{i+1}]$ and are individually convex or concave there (the lower and upper functions of a band may coincide at either end).
\end{proposition}
\begin{proof}
Choose a compact rectangle $P$ containing $X$ in its interior and a subanalytic cylindrical cell decomposition compatible with $X$ and that rectangle. Over each one-dimensional base cell $I$ in the first coordinate, the decomposition within the rectangle is given by a finite ordered list of continuous subanalytic graph functions and the open bands between consecutive graphs. Subdivide the base intervals finitely so that all graph functions are $C^2$ there and have second derivatives of constant weak sign or identically zero. This follows from definable $C^2$ cell decomposition (or one-variable regularity) and the finiteness of the sign intervals of the definable second derivatives. Boundedness and definable monotonicity give one-sided limits at the new endpoints. Convexity or concavity extends to the closed intervals by continuity.

For each open base interval, merge consecutive cells contained in $X$ whenever they give a single interval in the vertical fiber (including the graph between two present bands when it is contained in $X$). 

A fibrewise order-preserving piecewise linear interpolation between the graph values and a fixed ordered list of heights trivializes the stack over $I$ into a product with a fixed union of intervals and points. Its connected components are exactly the maximal connected vertical blocks. Each is a single graph or a band with specified inclusion of its lower and upper boundary. Their endpoint functions are among the original list, so have the asserted convexity properties. The vertical lines at the base subdivision points give the desired separators. Connected components of the fibres on those lines are intervals or points, with the appropriate inclusion of endpoints.
\end{proof}

\subsection{Open bands and a finite gluing principle}

We would like to include the case of sets which are not closed. The next lemma holds for any o-minimal structure. Note that any bounded subanalytic set is definable in the o-minimal structure of globally subanalytic sets.

\begin{lemma}[Length under definable perturbations]\label{lem:length-convergence}
Let $\gamma_\varepsilon\colon[0,1]\to\R^n$ for $0\leq\varepsilon<\varepsilon_0$ be a definable family of continuous curves such that $\gamma_\varepsilon\to\gamma_0$ uniformly as $\varepsilon\to0^+$. Then $\length(\gamma_\epsilon)\to\length(\gamma_0)$.
\end{lemma}
\begin{proof}
Every $\gamma_\varepsilon$ is rectifiable by finite coordinatewise monotonicity. By uniform monotonicity for definable families, each coordinate of $\gamma_\varepsilon-\gamma_0$ has at most $N$ monotone pieces with $N$ independent of $\varepsilon$. Its total variation is thus at most $2N\|\gamma_\varepsilon-\gamma_0\|_\infty$. The length of a vector-valued curve is bounded by the sum of the variations of its coordinates. By the triangle inequality for length,
\[
 \bigl|\length(\gamma_\epsilon)-\length(\gamma_0)\bigr|
 \leq\length(\gamma_\epsilon-\gamma_0)
 \leq 2nN\|\gamma_\epsilon-\gamma_0\|_\infty\longrightarrow0
\]
which ends the proof.
\end{proof}

\begin{lemma}[Missing boundary points]\label{lem:open-strip}
Let $C$ be as in Lemma~\ref{lem:strip}, with $f<g$ on $(a,b)$. Set
\[
 C^\circ=\{(x,y)\mid a<x<b,\ f(x)<y<g(x)\}.
\]
For every subanalytic $B$ such that $C^\circ\subset B\subset C$, we have $d_B=d_C|_{B\times B}$. In particular $B$ is rectifiably connected and its inner distance is globally subanalytic.
\end{lemma}
\begin{proof}
Only $d_B\leq d_C|_{B\times B}$ needs proof. Fix $p,q\in B$, and choose a continuous subanalytic parametrization $\gamma$ of a minimizing curve in $C$ by Lemma~\ref{lem:strip}. For $0<\varepsilon<1$ and $(x,y)\in C$, let
\[
 x_\varepsilon=(1-\varepsilon)x+\varepsilon(a+b)/2,\qquad
 y^*_\varepsilon=\max\{f(x_\varepsilon),\min\{y,g(x_\varepsilon)\}\}.
\]
Define
\[
 T_\varepsilon(x,y)=\left(x_\varepsilon,
 (1-\varepsilon)y^*_\varepsilon+\tfrac{\varepsilon}{2}
 [f(x_\varepsilon)+g(x_\varepsilon)]\right).
\]
These maps are continuous, form a definable family, and map $C$ into $C^\circ$. By uniform continuity of $f$ and $g$, they converge uniformly on $C$ to the identity. Lemma~\ref{lem:length-convergence} applied to $T_\varepsilon\circ\gamma$ therefore gives convergence of lengths to $d_C(p,q)$.

The continuous definable curves $\tau\mapsto T_\tau(p)$ and $\tau\mapsto T_\tau(q)$ for $0\leq\tau\leq\varepsilon$, with $T_0$ the identity, lie in $B$. Their lengths tend to zero by coordinatewise monotonicity near zero and continuity at zero. Concatenating these two short curves with $T_\varepsilon\circ\gamma$ and reversing the terminal one gives paths in $B$ from $p$ to $q$ of lengths tending to $d_C(p,q)$. This proves the claimed equality (without assuming existence of minimizers in $B$!).
\end{proof}
The next Lemma is also true for general definable sets. We do not assume the set to be closed or connected, hence the distance takes extended values.
\begin{lemma}[Finite gluing through convex separators]\label{lem:glue}
Let $X\subset\R^n$ be bounded and subanalytic, and let $S_1,\ldots,S_K$ be pairwise disjoint nonempty convex subanalytic sets, relatively closed in $X$. Suppose there are finitely many subanalytic sets $B_1,\ldots,B_M\subset X$ with subanalytic finite inner distances, such that each connected component of $X\setminus\bigcup_j S_j$ has its relative closure in $X$ contained in some $B_i$. We call the sets $S_j$ separators. Then the finite-valued graph of $d_X$ is globally subanalytic.
\end{lemma}
\begin{proof}
First we observe that arbitrary rectifiable curves in $X$, not just minimizers, admit a {\it shortcut procedure}. Let $\gamma\colon [0,1]\to X$ be rectifiable. For each separator $S_j$ such that $\gamma([0,1])\cap S_j\neq\varnothing$, the inverse image $\gamma^{-1}(S_j)$ is compact, because $S_j$ is relatively closed in $X$. Put $t_{j,-}:=\min\gamma^{-1}(S_j)$ and $t_{j,+}:=\max \gamma^{-1}(S_j)$, $I_j:=[t_{j,-},t_{j,+}]$ and replace the portion of $\gamma$ between these first and last meeting times with $S_j$ by the straight segment $[\gamma(t_{j,-}), \gamma(t_{j,+})]\subset S_j$, parametrized linearly on $I_j$ (if the interval is a singleton, we do nothing). Length does not increase, and the new inverse image of $S_j$ is a single closed interval. 

As the separators are disjoint, this replacement cannot introduce visits to any other separator. Nor can it divide an already connected inverse image of a different separator: the endpoints of the replacement interval belong to $S_j$ and hence lie outside that other inverse image. In other words, $I_j\cap I_k=\varnothing$ for $j\neq k$. Performing these operations once for each separator produces eventually a modification of the initial curve $\tilde{\gamma}\colon [0,1]\to X$ with $\length(\tilde{\gamma})\leq \length(\gamma)$ and for which each $\tilde{\gamma}^{-1}(S_j)$ is either empty or the closed interval $I_j$ defined above.

The complement of the union of these at most $K$ disjoint intervals has at most $K+1$ interval components $J_i$ in $[0,1]$. For each such interval $J_i$, there is one $C\in cc(X\setminus\bigcup_j S_j)$ such that $\tilde{\gamma}(J_i)\subset C$. Including the limiting endpoints of this subpath ${\tilde{\gamma}(J_i)}$ lies in the corresponding set $B_k\supset \cl_X{C}$ by assumptions. The other portions of $\tilde{\gamma}$ are contained in the individual separators. Add now the sets $S_j$ to the list of $B_i$ to form a finite list $\mathcal{F}$.

Consequently, every rectifiable path $\gamma$ can be replaced by one of no greater length which is a concatenation of at most $2K+1$ subpaths, each lying in some member of $\mathcal{F}$. We shall denote the elements of $\mathcal{F}$ by $D_k$.

For each sequence $\nu=(\nu_1,\ldots,\nu_m)$ of indices of this list $\mathcal{F}$ with $1\leq m\leq2K+1$, consider the set of transition lengths between two fixed points $p,q\in X$,
\[
 \mathcal L_\nu(p,q)=
 \left\{\sum_{j=1}^m d_{D_{\nu_j}}(z_{j-1},z_j)\mid 
 \begin{array}{l}
 z_0=p,\ z_m=q,\\
 z_{j-1},z_j\in D_{\nu_j}\ (1\leq j\leq m)
 \end{array}\right\}.
\]
In particular, each transition point belongs to the actual intersection of the successive pieces. These are definable families. When the union of these transition lengths sets is nonempty, we claim that
\[
 d_X(p,q)=\inf\bigcup_{1\leq|\nu|\leq2K+1}\mathcal L_\nu(p,q).\leqno{(*)}
\]
For each transition length, distance approximating subpaths in the indicated pieces can be concatenated with arbitrarily small total error (note that nothing guarantees the existence of a minimizer in $D_k$ hence the need for the approximations). Therefore, $d_X$ is no larger than any transition length. Conversely, apply the shortcut construction to any rectifiable competitor for $d_X(p,q)$. Its pieces give a transition length no greater than the competitor's length. Taking infima eventually proves $(*)$. It remains to observe that a finite-distance pair of points has a nonempty union of costs, and the converse follows by concatenation. Definability of the finite-valued graph follows from the definability of the finite families and of the infimum operation.
\end{proof}

\begin{remark}\label{rem:minimizing}
If a minimizing geodesic already exists, none of the shortcuts is needed: the inverse image of every convex separator is an interval or empty. Indeed any subpath between two points of a convex subset of $X$ has length at least their Euclidean distance, which the segment realizes. Equality in the Euclidean length inequality forces the minimizing subpath to lie on that segment. This proves the same $2K+1$ bound directly. The use of exact distances in $(*)$ distinguishes the construction from a finite-chain metric using Euclidean chord lengths on general nonconvex pieces.
\end{remark}

\section{The Hardt Conjecture}

\begin{theorem}[The bounded plane case]\label{Plane bdd}
    Let $X\subset \R^2$ be a bounded subanalytic set. Then the finite-valued graph of the inner distance $d_X$ is globally subanalytic.
\end{theorem}
\begin{proof}
We apply Proposition~\ref{prop:decomposition}: let $S_1,\ldots,S_K$ be the connected components of $X\cap\{x=a_i\}$, over all subdivision lines. They are convex (since they are vertical intervals or points), subanalytic, pairwise disjoint and relatively closed in $X$. In fact each is a connected component of a relatively closed fiber and hence relatively closed in that fiber.

For each $W\in cc(X\cap (a_i, a_{i+1})\times\R)$, take $B_W=X\cap\overline{W}$, its closure relative to $X$. These sets, together with the separators $S_j$ themselves, cover $X$. If $W$ is a graph, its Euclidean closure is the graph with its limiting endpoints. Any endpoint belonging to $X$ is adjoined to $B_W$, and Lemma~\ref{lem:arc} gives the metric $d_{B_W}$. Otherwise, the Euclidean closure of $W$ is the closed band (prism) between its continuously extended boundary functions, including the vertical intervals at both ends, if the case presents itself. This follows directly by taking limits in the bounding inequalities and approaching each limiting height by points of the open band. In particular $B_W$ contains the entire open band and is contained in the closed strip. Lemmas~\ref{lem:strip} and \ref{lem:open-strip} give its finite subanalytic inner distance. In the closed case, i.e. $X=\overline{X}$, we have $B_W=\overline{W}$, so the perturbation lemma is unnecessary.

Every connected component of of $X\setminus \bigcup_j S_j$ lies in one open strip $(a_i, a_{i+1})\times\R$ and is exactly a component $W$ described above. All hypotheses of Lemma~\ref{lem:glue} are therefore satisfied. Its formula proves global subanalyticity of the finite-valued graph of $d_X$.

If $X$ is connected, its finite cover by the relatively closed, rectifiably connected pieces $B_W$ and $S_j$ has connected intersection graph: otherwise two disjoint finite closed subunions would disconnect $X$. Thus all pairs have finite distance.
\end{proof}

\begin{remark}
The merging of adjoining cells is essential to the simple transition argument. Ordinary two-dimensional cells are disjoint, and their curved boundaries might be artificial interfaces inside $X$. Once maximal vertical blocks are used, transitions between different blocks are mediated by the finitely many vertical separators. Repeated visits to an individual nonconvex block are allowed; it is the number of separator visits that is controlled. Affine cuts used inside the proof of Lemma~\ref{lem:strip} do not need to be propagated through the cylindrical decomposition.
\end{remark}

\subsection{Dimension one case}
We prove two generalisations of Lemma \ref{wykres}. The first one is just the observation that we do not use in the latter the fact of being in the plane.
\begin{lemma}
Let $A \subset \mathbb{R}^{n}$ be a subanalytic cell of dimension one over $(0,1)$ extending by 0 to the origin. 
Then the inner distance $d_{A}$ is subanalytic.
\end{lemma}
\begin{proof}
From Lemma \ref{wykres} we know that the cell of dimension one in $\mathbb{R}^{2}$ can be parametrized BY $\tilde{\gamma} \colon [0,1) \rightarrow (t^{k},g(t))$ and since a cell of dimension one can be written as an `inductive graph' over cells of lower dimension we can parametrize $A$ by $\gamma \colon [0,1) \rightarrow (t^{k},g_{1}(t),...,g_{n-1}(t))$.
For $x_{i} = \gamma(t_{i})$ with $i=1,2$ we obtain as earlier$$d(x_{1},x_{2}) = \int_{t_{1}}^{t_{2}} \sqrt{k^{2}t^{2k-2}+g_{1}'(t)^{2}+ \cdots+ g_{n-1}'(t)^{2}} \ dt.$$ 
Since $g_{i}'$ are analytic, we have $g_{i}'(t)=t^{p_{i}}h_{i}(t)$ with $h_{i}(0) \neq 0, \ p_{i} \geq 0 $ and $h_i$ analytic. Then 
$$k^{2}t^{2k-2} + t^{2p_{1}}h_{1}(t)^{2}+\cdots+ t^{2p_{n-1}}h_{n-1}(t)^{2}=t^{2q}l(t)$$ where $q \geq 0$ and $l$  is analytic satisfying $l(t)>0$ for $t \in [0,1)$ and we proceed as in the Lemma \ref{wykres}.
\end{proof}
The second result is based on a slightly different point of view that we will need in a moment.

\begin{lemma}\label{lem:arc}
Let $F\colon (0,1)\to\R^n$ be a bounded, continuous, injective globally subanalytic map, extending continuously to $[0,1]$. Suppose also that its extension stays injective. The length function
\[
 \ell_F(t)=\length(F|_{[0,t]}),\qquad 0\leq t\leq 1,
\]
is finite and globally subanalytic. In particular the inner distance $d_\Gamma$ of the closed arc $\Gamma=F([0,1])$ is given by $|\ell_F(s)-\ell_F(t)|$. The same formula holds for the open arc (with either or both endpoints added).
\end{lemma}
\begin{proof}
We subdivide \([0,1]\) into finitely many open intervals $I_j$ on which $F$ is analytic. Near an endpoint $c$ of $I_j$, the Puiseux theorem applied to each component $F_i$ of $F$ gives a common positive integer $k$ so that the reparametrization $G(\tau):=F(c+\tau^k)$, or $F(c-\tau^k)$, as appropriate, extends analytically through $\tau=0$. Since $G$ is nonconstant by assumptions, its derivative has the form $G'(\tau)=\tau^j H(\tau)$, where $j\geq0$, $H$ is analytic and $H(0)\ne0$. For $\tau\geq0$ near zero,
\[
 |G'(\tau)|=\tau^j\sqrt{\sum_{i=1}^n H_i(\tau)^2}.
\]
The right-hand side extends analytically through zero. Its primitive is therefore analytic just as in our previous arguments, and the length function at the endpoint is a convergent Puiseux series of the original parameter.

At interior points of analycity subintervals the same argument applies separately to either side of any zero of $G'$, or directly where $G'$ is nonzero. The zeroes are finitely many on each compact subinterval unless the map is constant. These local descriptions, together with the finite endpoint descriptions, imply finite total length and global subanalyticity of the cumulative length on the compact interval. 

Since an injective compact arc is homeomorphic to an interval, the image of any joining path contains the intervening subarc and has length at least equal to the length of this subarc. Subanalycity of the distance now follows by projecting the graph of the length function formula along the subanalytic parametrization. The argument for an arc with missing endpoints is identical because the intervening subarc is in fact the same as earlier.
\end{proof}
\begin{remark}
In particular, for a bounded continuous (thus: globally) subanalytic scalar function $f$ on a compact interval, the distance along its graph is globally subanalytic. No analyticity at the endpoints in the original parameter is required, compare Lemma \ref{wykres}.
\end{remark}

\subsection{General case}

By a localisation argument we can now treat the general subanalytic case.
\begin{theorem}[The Hardt Conjecture]\label{Plane gen}
    Let $X\subset\R^n$ be subanalytic with either $n\leq 2$ or $\dim X=1$. Then $d_X$ is subanalytic as well.
\end{theorem}
\begin{proof}
For $n=1$ there is nothing to prove, for $n=2$ we have already the result when $X$ is bounded, by Theorem \ref{Plane bdd}. Now, the bounded one-dimensional case is done the following way. 
The compact subanalytic set $\overline X$ admits a finite subanalytic triangulation compatible with $X$. At any $a\in X$ we have $\dim_a X\leq 1$, whence the triangulation is in fact a finite embedded graph (possibly with isolated vertices). It has a finite vertex set $V$ and finitely many pairwise disjoint open arcs $A=\{\Gamma_1,\dots, \Gamma_k\}$. `Open' means here the arcs have no endpoints. The closure of each $\Gamma_i$ is a compact injective arc with a subanalytic parametrization and distinct endpoints belonging to $V$. Compatibility with $X$ means that for each $i$, either $\Gamma_i\subset X$ or $\Gamma_i\cap X=\varnothing$, and each vertex is either present or absent. For each $\Gamma_i\subset X$, add the endpoints belonging to $X$ to form a piece $X_i$ relatively closed in $X$. 

By Lemma~\ref{lem:arc}, each $X_i$ has finite globally subanalytic inner distance $d_{X_i}$. Remark that the points of $Z:=V\cap X$ are a finite family of convex separators, and the connected components of their complement in $X\setminus Z$ are exactly all the open arcs $\Gamma_i\subset X$. We apply Lemma~\ref{lem:glue} proving the assertion. Isolated vertices pose no difficulty. 

As in the plane case, connectedness implies rectifiable connectedness by the finite relatively closed cover.

For the rest of the proof, it is enough to remove the boundedness assumption in either of the remaining cases. Fix $(p_0,q_0,\lambda_0)\in\R^n\times\R^n\times\R$ and choose a bounded neighbourhood $U$ of $p_0$ and $M>\max\{0,\lambda_0\}+1$. Take a closed ball $\overline B(p_0,R)$ so large that every curve starting at a point of $U$ of length strictly less than $M$ is contained in this ball. Put $Y=X\cap\overline B(p_0,R)$. Its finite-valued distance graph is globally subanalytic by the bounded case.

For $p\in U$ and $q\in X$ such that $d_X(p,q)<M$, the arcs $\gamma_\nu\subset X$  with $\length(\gamma_\nu)$ tending down to $d_X(p,q)$ and all shorter than $M$ lie necessarily in $Y$. Hence $p,q\in Y$ and $d_Y(p,q)=d_X(p,q)$. Conversely, $d_Y(p,q)<M$ implies $d_X(p,q)<M$ in view of $d_X(p,q)\leq d_Y(p,q)$, hence the equality. Thus the finite-valued graphs agree in $U\times\R^n\times(-\infty,M)$. This proves subanalyticity at every ambient point, including possible accumulation points with endpoints not in $X$.

To see finiteness for a connected $X$, observe that each rectifiable path component of $X$ is relatively open: for $p_0\in X$, consider once again $Y=X\cap \overline B(p_0,R)$. This bounded set has finitely many connected components. They are relatively closed and hence also relatively open in that intersection, and the component of $p_0$ is rectifiably connected by the bounded case. Its relative neighbourhood of the point gives the assertion. Connectedness of $X$ now implies that there is a single rectifiable path component.
\end{proof}
From the proof we obtain a result we used in our first approach (unpublished but presented at several talks) which we find interesting in itself.
\begin{corollary}[The geodesic incidence set]\label{cor:lambda}
If $X$ is compact and subanalytic with $n\leq2$ or $\dim X\leq1$, the set $\Lambda_X$ consisting of points $(p,q,z)\in X^3$ for which $z\in\lambda_{p,q}$ where $\lambda_{p,q}$ is a minimizing path in $X$ i.e. $\length(\lambda_{p,q})=d_X(p,q)$, is globally subanalytic.
\end{corollary}
\begin{proof}
On the domain of finite distances, a minimizing path exists by the compactness argument of Lemma~\ref{lem:epi}. The incidence set is precisely
\[
 \Lambda_X=\left\{(p,q,z)\in X^3\mid\begin{array}{l}
 d_X(p,z),d_X(z,q),d_X(p,q)<\infty,\\
 d_X(p,z)+d_X(z,q)=d_X(p,q)
\end{array}\right\}.
\]
The inclusion from left to right follows from minimality of subpaths. In the other direction concatenate two minimizing paths using the defining equality. 

The set on the right is subanalytic by Theorem~\ref{thm:positive}.
\end{proof}
\begin{remark}
    Note that we do not claim uniqueness of the minimizing path and indeed it may not be unique in general. However, if the minimizer is unique (up to parametrization), the fibre over $(p,q)$ of $\Lambda_X$ is precisely its image. 
\end{remark}
\subsection{An additional result for the epigraphs}
Our first apporach was based on an observation that seems to us to be enough interesting to include it here. 
\begin{lemma}
Let $f$ be as in Lemma \ref{wykres}, $A:=\epi f \subset \mathbb{R}^{2}$. Then $d_{A}$ is subanalytic.
\begin{proof} 
First, for $a,b \in A$ there exists only one (up to a reparametrisation) path $\gamma \subset A$ connecting $a$ and $b$ and realizing $d_{A}(a,b)$.
Indeed, denote $a=(a_{1},b_{2})$ and $b=(b_{1},b_{2})$; without loss of generality $a_{1} \leq b_{1}$. Denote $C=cvx(\{y \leq f(x), \; x\in [a_{1},b_{1}]\} \subset \{a,b\})$ the convex hull. Observe that $$(\overline{C \backslash (int \; C)} \backslash \{a_{1},b_{1}\}\times \mathbb{R}) \cup \{a,b\}$$ is a graph \(\Gamma_{\varphi}\) of a subanalytic and bounded function $$\varphi\colon [a_{1},b_{1}] \rightarrow \mathbb{R}$$ satisfying $\varphi(t) \leq \max\{\max f,a_{2},b_{2}\}$ and thus continuous. In fact it is given by the formula $$\varphi(t)=\max\left \{y\in\R |\begin{array}{l} (t,y)=\lambda_{1}a+\lambda_{2}b+\sum_{i=3}^{5}\lambda_{i}(t_{i},f(t_{i})), \\ a_{1}\leq t_{3}\leq t_{4} \leq t_{5} \leq b_{1}, \lambda_{i} \leq 0, \sum_{1}^{5}\lambda_{i}=1\end{array}\right\}.$$ The curve we are looking for is $\lambda(t)=(t,\varphi(t))$.
Take $\gamma$ realizing $\gamma_{A}(a,b)$ parametrized by $[a_{1},b_{1}]$. It can be written as $\gamma(t)=t,\tilde(\gamma)(t)$. Then $$B:=\{y \leq \tilde{\gamma}(t), t \in [a_{1},b_{1}]\} \supset \{y \leq f(x), x\in [a_{1},b_{1}]\} \cup \{a,b\}.$$
Observe that if $\gamma$ is the shortest then this implies that $B$ is convex. Indeed, 
suppose not. Then there exist $x,y \in B, \; z \in [x,y] \backslash B$. Then $$B=\overline{B} \Longrightarrow \exists t_{1} < t_{2}\colon (\gamma(t_{1}),z],[z,\gamma(t_{2})) \subset \mathbb{R}^{2} \backslash B \subset A.$$ Changing $\gamma|_{[t_{1},t_{2}]}$ to a segment we shorten the path contrary to the assumption.
Then $B$ is convex so that $B \supset C$ whence $\tilde{\gamma} \geq \lambda$. Both functions are concave and continuous which gives $\length(\gamma) = \length(\tilde{\gamma}) \geq length(\lambda)$.

Now, for the unique shortest path we put $\lambda_{x,y}$, where $x,y \in A$, and we define the incidence set $\Lambda:=\{(x,y,z) \in A^{3}\mid z \in \lambda_{xy}\}$ which is subanalytic (instead of proving it we may invoke Corollary \ref{cor:lambda}). Thanks to Gabrielov's Theorem, $\# cc(\lambda_{xy} \cap \partial A) \leq N$ with $N$ independent of $x,y$. Finally, $$d_{A}(x,y)=\inf\left\{\sum_{i=0}^{N} \sigma(x_{i},x_{i+1})\mid x=x_{0}, y=x_{N+1}, x_{i} \in \partial A\right\}$$
where
 \[
\sigma(x_{i},x_{i+1}) = 
\begin{cases} 
 ||x_{i}-x_{i+1}|| & \text{if } [x_{i},x_{i+1}] \subset A\\
 d_{\partial A}(x_{i},x_{i+1}),       & \text{otherwise. }\end{cases}
\]
This ends the proof.
\end{proof}
\end{lemma}

\section{A counterexample in dimension three}
\label{subsec:hardt-counterexample}

The situation changes in dimension three already for a compact semialgebraic surface that is a $\mathscr{C}^{1,1/2}$ manifold with boundary and is Lipschitz normally embedded. Recall that $d_X(x,y)\geq ||x-y||$ obviously holds for any $x,y\in X$, but if for some constant $C\geq 1$ there is also $d_X(x,y)\leq C||x-y||$, for abritrary $x, y\in X$ and assuming $X$ to be rectifiable connected, then we say, following Birbrair and Mostowski \cite{BirbrairMostowski2000}, that $X$ is {\it Lipschitz normally embedded}. In such a set the inner metric is comparable to the outer, Euclidean one (a typical negative example is that of a cusp).

Theorem \ref{KO} of Kurdyka and Orro does not imply subanalyticity of the metric itself. The possibility of detecting a logarithmic term in distance asymptotics was raised in the report of Grieser and Grandjean \cite{GrieserGrandjean2007}. We exhibit such a term by elementary two-sided length estimates, without solving the geodesic equations.

\begin{theorem}\label{thm:hardt-counterexample}
Let $O=(0,0,0)$ and put
\[
 X:=\{(x,y,z)\in\mathbb R^3:x^2+y^2\leq1,
 z=\tfrac23(x^2+y^2)^{3/4}\}.
\]
Then the inner metric $d_X$ is not subanalytic in any neighbourhood of $(O,O)$. Moreover, for $Q=(1,0,2/3)$ the function $p\mapsto d_X(p,Q)$ is not subanalytic at $O$.
\end{theorem}

The set $X$ is compact and connected, and is semialgebraic. 
Write
\[
 F(\rho,\varphi):=(\rho\cos\varphi,\rho\sin\varphi,\tfrac23\rho^{3/2}),
 \qquad 0\leq\rho\leq1.
\]
\begin{figure}[htbp]
  \centering
  \includegraphics[width=\linewidth]{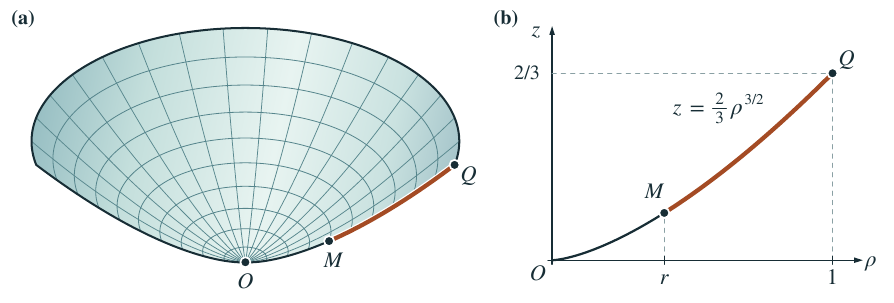}
  \caption{(a) The surface $X$ with a sector removed to
    expose a meridian. (b) The meridian profile in the
    $(\rho,z)$-plane. The highlighted arc from
    $M=F(r,0)$ to $Q=F(1,0)$ has length
    $\int_r^1\sqrt{1+\rho}\,d\rho$.
    Here $r=2/5$.}
  \label{fig:hardt-surface}
\end{figure}
For $\rho>0$ the induced metric is
\begin{equation}\label{eq:hardt-rot-metric}
 ds^2=a(\rho)^2\,d\rho^2+\rho^2\,d\varphi^2,
 \qquad a(\rho)=\sqrt{1+\rho}.
\end{equation}
Fix $0<r<R\leq1$ and $0\leq\alpha\leq\pi$. Put $P=F(r,\alpha)$, $Q_R=F(R,0)$, $D=d_X(P,Q_R)$ and
\[
 A=\int_r^R a(v)\,dv,\qquad I=\int_r^R\frac{a(v)}{v^2}\,dv,
 \qquad U=\frac{\alpha^2}{2I}.
\]

\begin{lemma}\label{lem:hardt-rot-estimate}
If $U\leq r$, then
\begin{equation}\label{eq:hardt-rot-estimate}
 U-\frac{2U^2}{r^2 I}\leq D-A\leq U.
\end{equation}
\end{lemma}
\begin{proof}
For the upper bound consider the curve $\gamma_*(\rho)=F(\rho,\varphi_*(\rho))$, where
\[
 \varphi_*(\rho)=\frac{\alpha}{I}\int_\rho^R\frac{a(v)}{v^2}\,dv.
\]
It joins the prescribed endpoints. By $\sqrt{1+w}\leq1+w/2$ for $w\geq0$,
\[
 D\leq L(\gamma_*)=\int_r^R a(\rho)
 \sqrt{1+\frac{\alpha^2}{I^2\rho^2}}\,d\rho\leq A+U.
\]
The choice of $\varphi_*$ minimizes the quadratic functional
$\frac12\int_r^R(\rho^2/a(\rho))\varphi'(\rho)^2\,d\rho$
with the given endpoint angles, as follows directly from Cauchy--Schwarz.

\begin{figure}[htbp]
  \centering
  \includegraphics[width=\linewidth]{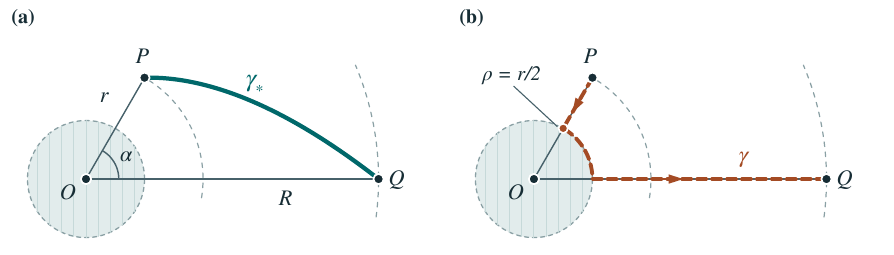}
  \caption{Projections onto the $(x,y)$-plane for
    $r=2/5$, $R=1$ and $\alpha=\pi/3$.
    (a) The comparison curve $\gamma_*$ joining $P$
    to $Q=Q_R$.
    (b) An illustrative path $\gamma$ reaching the
    boundary of the shaded disc $\rho\leq r/2$.
    To reach $Q$, it must return to radius $r$.}
  \label{fig:hardt-paths}
\end{figure}

For the lower bound let $\gamma$ be any rectifiable joining curve of length $L$ and set $E=L-A$. The map $(x,y,z)\mapsto(\sqrt{x^2+y^2},z)$ is nonexpanding and sends $X$ onto its meridian profile. Hence a portion with endpoint radii $b,c$ has length at least $|\int_b^c a(v)\,dv|$. In particular $E\geq0$. We may assume $E<U$, since otherwise the desired bound is immediate. If $\gamma$ reached radius $r/2$, the radial estimate would give
\[
 E\geq2\int_{r/2}^r a(v)\,dv\geq r\geq U,
\]
whic is a contradiction. Thus $\rho>r/2$ along $\gamma$.

We parametrise now $\gamma$ by arclength $s\in[0,L]$ and lift its angular coordinate continuously to $\mathbb R$. Both $\rho$ and the lifted angle $\varphi$ are absolutely continuous: locally they are smooth coordinates of a Lipschitz curve away from the axis, and compactness permits a finite subdivision. With $u=a(\rho)\rho'$ we have almost everywhere
\[
 u^2+\rho^2(\varphi')^2=1,\qquad
 \int_0^L u\,ds=A,\qquad \int_0^L\frac{u}{\rho^2}\,ds=I.
\]
The last two identities follow from the chain rule for primitives of $a(v)$ and $a(v)/v^2$, respectively. 
Since the net angular change is $-\alpha+2k\pi$ for some integer $k$, we have $\int_0^L|\varphi'|\,ds\geq\alpha$. Consequently,
\begin{align*}
 \alpha^2&\leq\left(\int_0^L\frac{\sqrt{1-u}\sqrt{1+u}}{\rho}\,ds\right)^2\\
 &\leq E\int_0^L\frac{1+u}{\rho^2}\,ds\\
 &=E\left(2I+\int_0^L\frac{1-u}{\rho^2}\,ds\right)
 \leq2IE+\frac{4E^2}{r^2}.
\end{align*}
Here $E=\int_0^L(1-u)\,ds$. Dividing by $2I$ and using $E<U$ gives $E\geq U-2U^2/(r^2I)$. Taking the infimum over all joining curves proves the lemma.
\end{proof}

\begin{proof}[Proof of Theorem~\ref{thm:hardt-counterexample}]
First take $r=\alpha=t$, $R=1$, and let $t\to0^+$. Set $\ell=\log(1/t)$ and
\[
 D_1(t)=d_X(F(t,t),Q),\qquad
 A_1(t)=\tfrac23(2^{3/2}-(1+t)^{3/2}).
\]
Since $a(v)/v^2=v^{-2}+\frac12v^{-1}+O(1)$ as $v\to0^+$,
\[
 I=t^{-1}+\tfrac12\ell+O(1),\qquad
 I^{-1}=t-\tfrac12t^2\ell+O(t^2).
\]
Thus $U\sim t^3/2$, so $U\leq r$ for small $t$, and $2U^2/(r^2I)=O(t^5)$. Lemma~\ref{lem:hardt-rot-estimate} yields
\begin{equation}\label{eq:hardt-fixed}
 D_1(t)-A_1(t)=\tfrac12t^3-\tfrac14t^4\ell+O(t^4).
\end{equation}
Let $H(t)=D_1(t)-A_1(t)-t^3/2$.
The two-sided estimate gives
\[
 G_-(t)\leq\frac{H(t)}{t^4}\leq G_+(t),
\]
where
\[
 G_+(t)=\frac{U-t^3/2}{t^4},\qquad
 G_-(t)=G_+(t)-\frac{2U^2}{t^6I},
\]
and $I$ and $U$ correspond to $r=\alpha=t$ and $R=1$.
These bounds are illustrated in
Figure~\ref{fig:hardt-log-bounds}.

\begin{figure}[htbp]
  \centering
  \includegraphics[width=\linewidth]{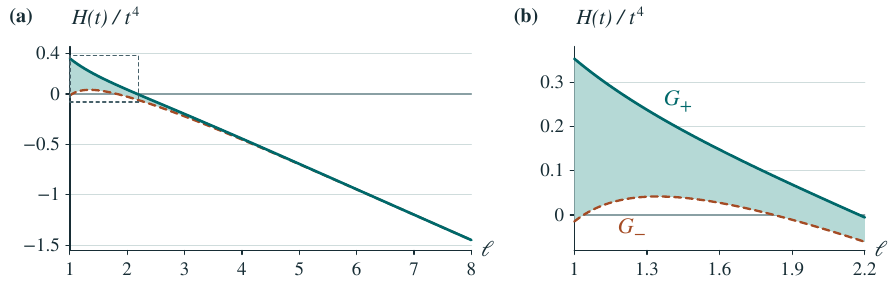}
  \caption{The enclosure
    $G_-(t)\leq H(t)/t^4\leq G_+(t)$ for $t=e^{-\ell}$.
    (a) The width of the enclosure is of order
    $e^{-\ell}$ as $\ell\to\infty$.
    (b) A magnified view for $1\leq\ell\leq 2.2$.
    The solid and dashed lines represent
    the upper and lower bounds, respectively.}
  \label{fig:hardt-log-bounds}
\end{figure}
Next take $r=t^2$, $R=\alpha=t$ and put
\[
 D_2(t)=d_X(F(t^2,t),F(t,0)),\qquad
 A_2(t)=\tfrac23((1+t)^{3/2}-(1+t^2)^{3/2}).
\]
Integration over $[t^2,t]$ gives
\[
 I=t^{-2}-t^{-1}+\tfrac12\ell+O(t),\qquad
 I^{-1}=t^2(1+t-\tfrac12t^2\ell+O(t^2)).
\]
Now $U\sim t^4/2$, hence $U\leq r$ for small $t$, and $2U^2/(r^2I)=O(t^6)$. Therefore
\begin{equation}\label{eq:hardt-diagonal}
 D_2(t)-A_2(t)=\tfrac12(t^4+t^5)-\tfrac14t^6\ell+O(t^6).
\end{equation}

After the substitution $t=s^2$, $s\geq0$, the endpoint curves extend analytically through zero. Indeed,
\begin{align*}
 F(s^2,s^2)&=(s^2\cos s^2,s^2\sin s^2,\tfrac23s^3),\\
 F(s^4,s^2)&=(s^4\cos s^2,s^4\sin s^2,\tfrac23s^6),\\
 F(s^2,0)&=(s^2,0,\tfrac23s^3).
\end{align*}
Both $A_i$ are analytic at zero. The radial lower bound and the meridian joining $O$ to $Q$ give $d_X(O,Q)=A_1(0)$; the displayed asymptotics show that $D_1(t)\to A_1(0)$ and $D_2(t)\to0$.

Suppose that the distance function in either assertion of the theorem were subanalytic at the indicated point. Pulling back its graph by the corresponding analytic endpoint map, and restricting to a sufficiently small compact neighbourhood of the limiting graph point, shows that $s\mapsto D_i(s^2)$ is globally subanalytic on a small right-hand interval. Composition with the semialgebraic square root gives the same conclusion for $D_i(t)$. Subtracting $A_1(t)+t^3/2$ or $A_2(t)+(t^4+t^5)/2$, respectively, gives a globally subanalytic function $h$ satisfying
\[
 h(t)=-\tfrac14t^m\log(1/t)+O(t^m),\qquad m\in\{4,6\}.
\]
In particular $h(t)/t^m\to-\infty$, whereas $h(t)/t^{m-\varepsilon}\to0$ for every $\varepsilon>0$. By the Puiseux theorem for globally subanalytic functions (see \cite{Valette2025}), a nonzero germ of this kind must satisfy $h(t)\sim ct^\beta$ with $c\ne0$ and $\beta\in\mathbb Q$. The first limit forces $\beta<m$, while the second, with $\varepsilon=m-\beta$, excludes this possibility. This proves both assertions.
\end{proof}

\begin{remark}[Regularity and normal embedding]
The graphing function $f(x,y)=\frac23(x^2+y^2)^{3/4}$ is $\mathscr{C}^{1,1/2}$: its gradient away from zero is $(x,y)/(x^2+y^2)^{1/4}$, extends by zero, and is $1/2$-H\"older continuous. For completeness, writing $v,w\in\mathbb R^2$ with $|v|\geq|w|$ and $h=|v-w|$, the case $h\geq|v|/2$ follows from $|\nabla f(v)|+|\nabla f(w)|\leq2\sqrt{|v|}$. Otherwise the segment from $v$ to $w$ would stay at radius at least $|v|/2$ and the derivative of the gradient is bounded there by a constant times $|v|^{-1/2}$, giving the same H\"older estimate. On the unit disk $|\nabla f|\leq1$. Lifting a straight segment in the disk to the graph consequently gives
\[
 |p-q|\leq d_X(p,q)\leq\sqrt2\,|p-q|\qquad(p,q\in X).
\]
Thus the counterexample is Lipschitz normally embedded and is a $\mathscr{C}^{1,1/2}$ manifold with boundary, analytic away from $O$ (in the sense of an analytic manifold with boundary at the outer circle).
\end{remark}

\begin{remark}[Relation to Clairaut's formula]
The construction is related to Koval's investigation \cite{Koval2024}, motivated by Hardt's conjecture, of curves obtained by nearest-point projection of ambient chords. It seemed natural to expect that a curve obtained in this way, obviously subanalytic, would be a geodesic. However, his cylinder example shows that such projected curves need not be geodesics; \cite{Koval2024} Theorem~2 extends Clairaut's relation to revolution hypersurfaces. In fact, at the moment of publication we were shyly discussing the possibility of obtaining a counter-example to the Hardt Conjecture.

On the smooth part of $X$, the classical Clairaut relation for a unit-speed geodesic is $\rho^2\dot\varphi=c$ (a signed constant), or $\rho\sin\theta=c$ with an oriented angle $\theta$ to the meridian. On an outward radially monotone geodesic segment with $|c|<\rho$, equation~\eqref{eq:hardt-rot-metric} gives
\[
 \frac{d\varphi}{d\rho}=\frac{c\,a(\rho)}{\rho^2\sqrt{1-c^2/\rho^2}}.
\]
For fixed $0<r<R$, its linearization at $c=0$ has coefficient $a(\rho)/\rho^2$, precisely the integrand defining $I$. Thus $I$ measures the first-order angular response of a meridian to a perturbation of the Clairaut constant. The term $1/(2\rho)$ in that coefficient explains the logarithmic contribution. The two-sided estimate above makes this mechanism rigorous without requiring a global description of minimizing geodesics or a uniform expansion of their equations as $r\to0$.
\end{remark}

\end{document}